\documentclass {article}
\usepackage{latexsym, amsfonts}
\usepackage{amssymb, amsmath}
\usepackage{amsfonts, latexsym}
\usepackage{hyperref}
\usepackage{cite}
\usepackage{color}
\newcommand{\qed}{\hfill $\square$ \vspace{2mm}}
\newcommand{\proof}{\noindent \textit{Proof. \ }}
\newcommand{\fix}{\mathrm{fix\, }}

\newcommand{\im}{\mathrm{im\, }}
\newcommand{\opd}{\mathrm{opd\, }}
\newcommand{\rank}{\mathrm{rank\, }}

\newtheorem{theorem}{Theorem}[section]
\newtheorem{remark}[theorem]{Remark}
\newtheorem{lemma}[theorem]{Lemma}

\newtheorem{corollary}[theorem]{Corollary}
\newtheorem{proposition}[theorem]{Proposition}

\date{}

\begin{document}

\title{Isolated subsemigroups of orientation-preserving and order-decreasing transformation semigroups}

\author{Gonca Ay\i k$^{1}$,  Hayrullah Ay\i k$^{2}$, Ilinka Dimitrova$^{3}$, J\"{o}rg Koppitz$^{4,*}$\vspace{3mm}\\
	$^{1}$Department of Mathematics, \c{C}ukurova University, Adana, Turkey \\ E-mail: agonca@cu.edu.tr\\
	$^{2}$Department of Mathematics, \c{C}ukurova University, Adana, Turkey \\ E-mail: hayik@cu.edu.tr\\
	$^{3}$Faculty of Mathematics and Natural Science, \\
	South-West University "Neofit Rilski", Blagoevgrad, Bulgaria \\ E-mail: ilinka\_dimitrova@swu.bg\\
	$^{4}$Institute of Mathematics and Informatics,\\
	Bulgarian Academy of Sciences, Sofia, Bulgaria\\ E-mail: koppitz@math.bas.bg}

\date{}
\maketitle
\let\thefootnote\relax\footnote{$^{*}$ Corresponding author.}

\maketitle

\noindent \textbf{Abstract.} The aim of this study is to classify all (completely) isolated, and all convex subsemigroups of $\mathcal{OPD}_{n}$, the semigroup of all orientation-preserving and order-decreasing transformations on the finite chain $X_{n}=\{1<\cdots <n\}$. Moreover, the ranks of some completely isolated and all convex subsemigroups of $\mathcal{OPD}_{n}$ are determined. 

\vspace{2mm}

\vspace{2mm}

\section{Introduction and Preliminaries}

Let $n\in \mathbb{N}$ ($\mathbb{N}$ denotes the set of positive integers), and let $X_{n}=\{1,\ldots ,n\}$ with its natural order $\leq$. The set $\mathcal{T}_{n}$ of all maps from $X_{n}$ to itself, is a semigroup under composition, and called the full transformation semigroup on $X_{n}$. A transformation $\alpha\in \mathcal{T}_{n}$ is called \emph{order-preserving} if $x<y$ implies $x\alpha\leq y\alpha$ for all $x,y \in X_{n}$,\, \emph{order-decreasing} if $x\alpha\leq x$ for all $ x\in X_{n}$, and \emph{orientation-preserving} if the sequence $(1\alpha, 2\alpha, \ldots , n\alpha)$ is cyclic, i.e. there exists no more than one $i$ such that $i\alpha> (i+1)\alpha$, where $(n+1)\alpha =1\alpha$. The subsemigroups of $\mathcal{T}_{n}$ consisting of all order-decreasing transformations, all orientation-preserving transformations, and all order-preserving transformations are denoted by $\mathcal{D}_{n}$,\, $\mathcal{OP}_{n}$, and $\mathcal{O}_{n}$, respectively. Moreover, we denote the subsemigroups consisting of all order-preserving transformations, and consisting of all orientation-preserving transformations in $\mathcal{D}_{n}$ by $\mathcal{C}_{n}$ and $\mathcal{OPD}_{n}$, respectively. It is clear that $\mathcal{O}_{n}$ is a subsemigroup of $\mathcal{OP}_{n}$, and so $\mathcal{C}_{n}$ is a subsemigroup of $\mathcal{OPD}_{n}$. It is shown in \cite[Proposition 2.3]{CH} that any non-constant $\alpha\in \mathcal{OP}_{n}$ is order-preserving if and only if $1\alpha < n\alpha$. Therefore, for every $\alpha\in \mathcal{OPD}_{n} \setminus \mathcal{C}_{n}$, we have $n\alpha \leq 1\alpha =1$, i.e. $n\alpha =1$. For $\alpha\in \mathcal{OPD}_{n}$ and $m\in X_{n}$, we denote the restriction of $\alpha$ to $X_{m}$ by $ \alpha_{\mid_{X_{m}}}$ and define the \emph{order-preserving degree} of $\alpha$ by
$$
\opd (\alpha) =\max \{m\in X_{n} : \alpha_{\mid_{X_{m}}}\in  \mathcal{O}_{m}\}. 
$$
Notice that $\opd(\alpha) =n$ for every $\alpha \in \mathcal{C}_{n}$, and that $2\leq \opd(\alpha) \leq n-1$ for every $\alpha \in \mathcal{OPD}_{n} \setminus \mathcal{C}_{n}$.

\smallskip

The \emph{image} and \emph{fix} of $\alpha\in \mathcal{T}_{n}$ are defined by $\im(\alpha) =\{ x\alpha : x\in X_{n}\}$ and $\fix(\alpha) =\{ x\in X_n: x\alpha=x\}$,
respectively. For $1\leq r\leq s\leq n$, the set $[r,s]=\{ x\in X_{n} : r\leq x\leq s\}$ is called an \emph{interval} or a \emph{convex subset} of $X_{n}$. A partition $\{ A_{1}, \ldots ,A_{t} \}$ of $X_{n}$ is called a \emph{convex partition} if for each $1\leq i\leq t$,\, $A_{i}$ is a convex subset of $X_{n}$. For any two nonempty subsets $Y$ and $Z$ of $X_{n}$, we write $Y<Z$ if $y<z$ for all $y\in Y$ and $z\in Z$. A partition $\{ A_{1}, \ldots ,A_{t} \}$ of $X_{n}$ is called an \emph{ordered partition} if $A_{i}< A_{i+1}$ for each $1\leq i\leq t-1$, and we write $(A_{1}, \ldots ,A_{t})$ whenever $\{ A_{1}, \ldots ,A_{t} \}$ is an ordered partition. Let $\alpha \in \mathcal{OPD}_{n}$ such that $\im(\alpha) =\{a_{1}<\cdots <a_{t}\}$. Also let $\opd(\alpha) =m$,\, $A_{1} =\{ x\in X_{m} : x\alpha=1\}$,\, $A_{i} =a_{i}\alpha^{-1}$ for each  $2\leq i\leq t$, and $A_{t+1}=\{ x\in [m+1,n] : x\alpha=1\}$. Clearly $a_{i}\leq \min(A_{i})$ for each  $1\leq i\leq t$,\, $a_{1}=1$ and $1\in A_{1}$. If $\alpha \in \mathcal{C}_{n}$, then $A_{t+1} =\emptyset$ and $(A_{1}, \ldots ,A_{t})$ is an ordered and convex partition of $X_{n}$, and if $\alpha \in \mathcal{OPD}_{n} \setminus \mathcal{C}_{n}$, then  $2\leq t\leq n-1$, and $(A_{1}, \ldots ,A_{t} ,A_{t+1})$ is an ordered convex partition of $X_{n}$. Thus, we can illustrate $\alpha$ in the following tabular form:
\begin{eqnarray}\label{e1}
	\alpha=\left( \begin{matrix}
	A_{1}\hspace{-3mm} &<A_{2}\hspace{-3mm} &<\cdots \hspace{-3mm} &<A_{t}\hspace{-3mm} &<A_{t+1}\\
	1\hspace{-3mm} &<a_{2}\hspace{-3mm} &<\cdots \hspace{-3mm} &<a_{t}\hspace{-3mm} &\, 1 
	\end{matrix}\right) 
\end{eqnarray}  
with the assumption that $A_{t+1} =\emptyset$ if $\alpha \in \mathcal{C}_{n}$. 

\smallskip

It is straightforward to verify that $\fix (\alpha\beta) =\fix (\alpha)\cap \fix 
(\beta)$ for all $\alpha ,\beta \in \mathcal{D}_{n}$ (see, for example \cite[Lemma 1.1]{LU}). Since $\mathcal{OPD}_{n}$ is a subsemigroup of $\mathcal{D}_{n}$, we also have the following.

\begin{remark}\label{r1}
	Let $\alpha, \beta\in \mathcal{OPD}_{n}$. Then $\fix(\alpha \beta)= \fix(\alpha) \cap \fix(\beta)$, and so $\fix(\alpha^{r})=\fix(\alpha)$ for each $r\in \mathbb{N}$. 
	\hfill $\square$
\end{remark}

Let $U$ be any nonempty subset of a semigroup. We denote the set of all idempotent elements of $U$ by $E(U)$, i.e. $E(U)=\{ \xi\in U : \xi^{2}=\xi \}$. It is clear that $\alpha\in \mathcal{T}_{n}$ is an idempotent if and only if $\fix(\alpha) =\im(\alpha)$. If exists, we denote the zero element of a semigroup $S$ by $0$, i.e. $0\cdot s=s\cdot 0=0$ for all $s\in S$. Let $a$ be an arbitrary element of a semigroup $S$ with $0$. If $a^{r}=0$ for some $r\in \mathbb{N}$, then $a$ is called a \emph{nilpotent element} of $S$, and we denote the set of all nilpotent elements of $S$ by $N(S)$. Moreover, $S$ is called a \emph{nilpotent semigroup} if $S^{m}=\{0\}$ for some $m\in \mathbb{N}$. It is a well-known fact that a finite semigroup $S$ with $0$ is nilpotent if and only if every element of $S$ is nilpotent, or equivalently, $0$ is the unique idempotent element of $S$ (see, for example \cite[Proposition 8.1.2]{GM}). Clearly, 
$0_{n} =\left( \begin{matrix}
	1 & 2 & \cdots & n \\ 
	1 & 1 & \cdots & 1  
\end{matrix}\right)$ 
is the zero element of $\mathcal{D}_{n}$, and so of $\mathcal{C}_{n}$ and $\mathcal{OPD}_{n}$ since $1\alpha =1$ for every $\alpha \in \mathcal{D}_{n}$. It is easy to see that $\alpha \in \mathcal{D}_{n}$ is nilpotent if and only if $\fix(\alpha)= \{1\}$. Thus, we have $N(\mathcal{U}_{n}) =\{ \alpha\in \mathcal{U}_{n} : \fix (\alpha )=\{ 1\} \}$ 
for all $\mathcal{U}_{n} \in\{ \mathcal{D}_{n}, \mathcal{C}_{n}, \mathcal{OPD}_{n} \}$. Thus, by Remark \ref{r1}, we notice that $N(\mathcal{U}_{n})$ is a subsemigroup of $\mathcal{U}_{n}$ for all $\mathcal{U}_{n} \in\{ \mathcal{D}_{n}, \mathcal{C}_{n}, \mathcal{OPD}_{n} \}$.

\smallskip

Let $A$ be a nonempty subset  of a semigroup $S$. The smallest subsemigroup of $S$ containing $A$ is denoted by $\langle A\, \rangle$, and $A$ is called a generating set of $S$ if $S=\langle A\, \rangle$. The \emph{rank} of a finite semigroup $S$ is defined by $\rank(S)=\min \{\, \lvert A\rvert :\langle A\, \rangle =S\, \}$. An element $a$ of a semigroup $S$ is called \emph{undecomposable}, if $a\neq st$ for all $s,t\in S\setminus \{a\}$, and each element in $S\setminus S^{2}$ (if exists) is called \emph{irreducible}. Clearly, every generating set of $S$ contains all undecomposable and all irreducible elements in $S$. It is easy to see that $S\setminus S^{2}$ is the unique minimal generating set of $S$ if $S$ is a finite nilpotent semigroup.

\smallskip

Let
$1_{n} =\left( \begin{matrix}
	1 & 2 & \cdots & n \\ 
	1 & 2 & \cdots & n  
\end{matrix}\right)$, 
the identity element of $\mathcal{T}_{n}$. Since the identity and zero elements must be different, $\mathcal{D}_{n}(1_{n}) =\mathcal{OPD}_{n}(1_{n}) =\{1_{n}\}$ is a semigroup without zero. Notice that $1_{n}$ is the unique permutation element in $\mathcal{OPD}_{n}$. Thus, we consider idempotents of $\mathcal{OPD}_{n} \setminus \{1_{n}\}$, i.e. the singular idempotents of $\mathcal{OPD}_{n}$, in order to construct nilpotent subsemigroups of $\mathcal{OPD}_{n}$. 

\smallskip

For any singular idempotent $\xi$ in $\mathcal{C}_{n}$, it is shown in \cite[Theorem 2.4]{AK} that $\mathcal{C}_{n}(\xi)$ is the unique isolated nilpotent subsemigroup of $\mathcal{C}_{n}$ with zero element $\xi$. For any singular idempotent  $\xi$ in $\mathcal{D}_{n}$, it is shown in \cite[Theorem 2.4]{YA} that $\mathcal{D}_{n}(\xi)$ is the unique isolated nilpotent subsemigroup of $\mathcal{D}_{n}$ with zero element $\xi$. 

\smallskip

Let $T$ be a proper subsemigroup of a semigroup $S$. If $T$ is not contained in any other proper subsemigroup of $S$, then $T$ is called \emph{maximal}. Moreover, $T$ is called
\begin{itemize}
	\item \emph{isolated} provided that for all $a\in S$, the condition $a^{m}\in T$ for some $m\in \mathbb{N}$ implies $a\in T$;
	\item \emph{completely isolated} provided that for all $a,b\in S$, $ab\in T$ implies $a\in T$ or $b\in T$; and
	\item \emph{convex} provided that for all $a,b\in S$, $ab\in T$ implies $a,b\in T$.
\end{itemize}
Then it is clear that every completely isolated subsemigroup is isolated, that every convex subsemigroup is completely isolated. We should notice that if $T$ is a convex subsemigroup of a monoid $S$ with the identity $e$, then we have $e\in T$ since $ea=ae=a\in T$ for every $a\in T$. A general characterization of isolated subsemigroups of a semigroup is well known. For an idempotent $\xi$ of $S$, we put
$$
S(\xi)=\{ a\in S: a^{m} =\xi\,\mbox{ for some }\, m\in \mathbb{N}\}.
$$
\begin{lemma}\label{l2}\cite[Lemma 5.3.4]{GM}
	Let $S$ be a finite semigroup, and let $T$ be a subsemigroup of $S$. If $T$ is isolated, then for every $\xi\in E(T)$,\, $S(\xi)$ is a subsemigroup of $T$, and moreover, $T=\bigcup \limits_{\xi\in E(T)} S(\xi)$. \hfill $\square$
\end{lemma}
(For other terms in semigroup theory, we refer to \cite{H}.)

\smallskip

In 2008, V. Mazorchuk and G. Tsyaputa classified the isolated, the completely isolated, and the convex subsemigroups of $T_{n}$, considered as the semigroup with respect to a sandwich operation \cite{MT}. Recently, the isolated, the completely isolated, and the convex subsemigroups of $\mathcal{C}_{n}$ were determined by E. Korkmaz and H. Ay\i k \cite{AK}. Later in \cite{YA}, M. Ya\u{g}c{\i} and H. Ay\i k determined the (completely) isolated and the convex subsemigroups of $\mathcal{D}_{n}$. We want to mention that the (completely) isolated and the convex subsemigroups of monoids of partial transformations were also classified. For example, in \cite{GK}, O. Ganyushkin and T. Kormysheva classified the isolated and the completely isolated subsemigroups of the symmetric inverse semigroup (see also \cite{T}). Later, the authors of \cite{LLY} give a complete classification of the (completely) isolated and the convex subsemigroups of the semigroup consisting of all partial injections with an image set of size less than or equal to $r$, $0\leq r\leq n-1$, joined with all cycles of length $n$. 

The present paper deals with (completely) isolated and convex subsemigroups of $\mathcal{OPD}_{n}$. For each nonempty subset $Y$ of $X_{n}$, we define the following two sets:
\begin{eqnarray*}
	&&\mathcal{OPD}_{n}(Y) =\{\alpha \in \mathcal{OPD}_{n} : \fix(\alpha) =Y\}\,\, \mbox{ and} \\
	&&\mathcal{OPD}_{n}[Y] =\{\alpha \in \mathcal{OPD}_{n} : Y\subseteq \fix(\alpha) \}.
\end{eqnarray*}
By Remark \ref{r1}, it is easy to verify that $\mathcal{OPD}_{n}[Y]$ is convex subsemigroup of $\mathcal{OPD}_{n}$. In addition, it is clear that $\mathcal{OPD}_{n} [\{1\}]= \mathcal{OPD}_{n}$ and $\mathcal{OPD}_{n}[X_{n}]=\{1_{n}\}$. On the other hand, it will turn out that $\mathcal{OPD}_{n}(Y)$ is an isolated subsemigroup of $\mathcal{OPD}_{n}$. In the next section, we classify the isolated, completely isolated, and convex subsemigroups of $\mathcal{OPD}_{n}$. In particular, we prove that the convex subsemigroups of $\mathcal{OPD}_{n}$ are exactly the semigroups of the form $\mathcal{OPD}_{n}[Y]$, $\{1\} \subseteq Y\subseteq X_{n}$. So, subsemigroups of $\mathcal{OPD}_{n}$ of the form $\mathcal{OPD}_{n}(Y)$ and $\mathcal{OPD}_{n}[Y]$, respectively, $\{1\} \subseteq Y\subseteq X_{n}$, are of particular interest. Therefore, we study these more intensively in the third section. In fact, we determine the minimum generating set for these ones.

\section{Isolated and convex subsemigroups of $\mathcal{OPD}_{n}$}

From now on, we suppose $n\geq 3$ since $\mathcal{OPD}_{n} =\mathcal{C}_{n}$ for $n=1,2$. Because of Lemma \ref{l2}, we need to first consider the set $\mathcal{OPD}_{n}(\xi)$ for nonzero singular $\xi\in E(\mathcal{OPD}_{n})$. 

\begin{lemma}\label{l3} \cite[Lemmas 2 and 4]{D2}
	Let $\xi, \xi_{1}, \xi_{2}\in E(\mathcal{OPD}_{n})$ such that $\xi\neq 0_{n}$, and let $\alpha\in \mathcal{OPD}_{n}$. Then we have the followings: 
	\begin{itemize}
	\item [$(i)$]  $\xi_{1} =\xi_{2}$ if and only if $\fix(\xi_{1}) =\fix(\xi_{2})$ and $\opd(\xi_{1}) =\opd(\xi_{2})$; and
	\item [$(ii)$] $\alpha \in \mathcal{OPD}_{n}(\xi)$ if and only if $\fix(\alpha) =\fix(\xi)$ and $\opd(\alpha) =\opd(\xi)$. \hfill $\square$
	\end{itemize}
\end{lemma}

Moreover, it is shown in \cite[Theorem 5]{D2} that for any $\xi\in \mathcal{OPD}_{n}$, if $\mathcal{OPD}_{n}(\xi) \neq \{\xi\}$, then $\mathcal{OPD}_{n}(\xi)$ is a nilpotent subsemigroup of $\mathcal{OPD}_{n}$ with zero element $\xi$. In particular, we have the following.

\begin{lemma}\label{l4}
	For any idempotent $\xi$ in $\mathcal{OPD}_{n}$, if $\mathcal{OPD}_{n}(\xi) \neq \{\xi\}$, then $\mathcal{OPD}_{n}(\xi)$ is the unique isolated nilpotent subsemigroup of $\mathcal{OPD}_{n}$ with zero element $\xi$. 
\end{lemma}

\proof We need to show that $\mathcal{OPD}_{n}(\xi)$ is isolated, and its uniqueness. For $\alpha\in \mathcal{OPD}_{n}$, if $\alpha^{k} \in \mathcal{OPD}_{n}(\xi)$ for some $k\in \mathbb{N}$, then $\alpha^{km} =(\alpha^{k})^{m} =\xi$ for some $m\in \mathbb{N}$, and so $\alpha \in \mathcal{OPD}_{n}(\xi)$. Thus, $\mathcal{OPD}_{n}(\xi)$ is isolated.  

\smallskip

Let $T$ be any isolated nilpotent subsemigroup of $\mathcal{OPD}_{n}$ with zero element $\xi$. Since $T$ is nilpotent, $E(T)=\{\xi\}$, and so by Lemma \ref{l2}, $T=\mathcal{OPD}_{n}(\xi)$, as required. \qed

Let $Y$ be any subset of $X_{n}$ containing $1$, and let $p=\max(Y)$. Clearly, $p\leq \opd(\alpha)$ for all $\alpha \in \mathcal{OPD}_{n}$ with $\fix(\alpha)=Y$. For each $p\leq r\leq n$, by Lemma \ref{l3} $(i)$, there exists a unique idempotent $\xi$ in $\mathcal{OPD}_{n}$ such that $\fix(\xi)=Y$ and $\opd(\xi)=r$. Therefore, it is clear that the set
$$E_{Y}= E(\mathcal{OPD}_{n}(Y)) =\{ \xi : \fix(\xi)=Y \mbox{ and } p\leq \opd(\xi)\leq n \}$$
is a left zero semigroup. We also notice that if $\xi\in E_{Y}$, then $\xi \beta= \xi$ for all $\beta \in  \mathcal{OPD}_{n}[Y]$, and so each element of $E_{Y}$ is a left zero element of $\mathcal {OPD}_{n}[Y]$. However, if $\zeta\in E(\mathcal{OPD}_{n}[Y]) \setminus E_{Y}$ exists, then $\zeta\, \xi \neq \zeta$ since $\fix(\zeta\, \xi)=Y \neq \fix(\zeta)$ for every $\xi\in E_{Y}$. Moreover, we have the following result.

\begin{theorem}\label{t5}
	Let $Y$ be any subset of $X_{n}$ containing $1$. Then the following statements hold.
	\begin{itemize}
		\item [$(i)$] $\mathcal{OPD}_{n}(\xi) \subseteq \mathcal{OPD}_{n}(Y)$ for each $\xi\in E_{Y}$;
		\item [$(ii)$] $\mathcal{OPD}_{n}(Y)$ is an isolated subsemigroup with $\mathcal{OPD}_{n}(Y) =\bigcup \limits_{\xi\in E_{Y}} \mathcal{OPD}_{n}(\xi)$; and 
		\item [$(iii)$] $\opd(\xi_{1} \xi_{2})= \opd(\xi_{1})$ for all  $\xi_{1}, \xi_{2}\in   E_{Y}$.		 
	\end{itemize}
\end{theorem}

\proof $(i)$ Let $\xi\in E_{Y}$ and $\alpha\in \mathcal{OPD}_{n}(\xi)$. Then $\alpha^{m} =\xi$ for some $m\in \mathbb{N}$. Since $\alpha\in \mathcal{OPD}_{n}$, we have $\fix(\alpha)= \fix(\alpha^{m}) =\fix(\xi)=Y$ by Remark \ref{r1}. Therefore, we obtain $\alpha\in \mathcal{OPD}_{n}(Y)$, and so $\mathcal{OPD}_{n}(\xi) \subseteq \mathcal{OPD}_{n}(Y)$.

$(ii)$ Let $\alpha\in \mathcal{OPD}_{n}$ be such that $\alpha^{m} \in \mathcal{OPD}_{n}(Y)$ for some $m\in \mathbb{N}$. Since $\fix(\alpha)= \fix(\alpha^{m}) =Y$, it follows that $\alpha\in \mathcal{OPD}_{n}(Y)$. Therefore, $\mathcal{OPD}_{n}(Y)$ is isolated, and by Lemma \ref{l4}, we obtain $\mathcal{OPD}_{n}(Y) =\bigcup \limits_{\xi\in E_{Y}} \mathcal{OPD}_{n}(\xi)$.     

\smallskip

$(iii)$ Let $\max(Y)=p$. When $p=1$ or $p=n$, the set $E_{Y}$ consists of a single element, so the case is trivial. We suppose that $1<p<n$. Let $\xi_{1}, \xi_{2}\in E_{Y}$, and let $\opd(\xi_{1}) =m$. Since $\xi_{1}$ is order-preserving on $X_{m}$, it follows that $m\xi_{1} \xi_{2} =p\xi_{2} =p$, and so $\opd(\xi_{1} \xi_{2})\geq m$. For the case $m=n$, the result is clear. For the case $2\leq m\leq n-1$, since $x\xi_{1} \xi_{2}= 1\xi_{2}= 1$ for all $x\in [m+1,n]$, we conclude that $\opd(\xi_{1} \xi_{2})=m$, as claimed. \qed

A commutative semigroup whose elements are idempotents is called a \emph{semilattice}. Let $\mathcal{SL}_{n}$ denote the set of all subsets of $X_{n}$. With the multiplication in $\mathcal{SL}_{n}$, defined by $U\cdot V=U\cap V$,\, $\mathcal{SL}_{n}$ is a semilattice, which is called the \emph{free semilattice} on $X_{n}$. Furthermore, if we let
$$\mathcal{SL}_{n}(1) =\{ Y\in \mathcal{SL}_{n} : 1\in Y\},$$
then it is clear that $\mathcal{SL}_{n}(1)$ is a semilattice, and isomorphic to $\mathcal{SL}_{n-1}$. 

\begin{proposition}\label{p6}
	If $T$ is an isolated subsemigroup of $\mathcal{OPD}_{n}$, then
	$$F(T) =\{ \fix(\xi) : \xi \in E(T) \}$$ 
	is a subsemigroup of $\mathcal{SL}_{n}(1)$.
\end{proposition}

\proof Let $Y_{1}$ and $Y_{2}$ be arbitrary two elements of $F(T)$, and let $\xi_{1},\xi_{2}\in E(T)$ such that $\fix(\xi_{1}) =Y_{1}$ and $\fix(\xi_{2}) =Y_{2}$. Since $T$ is finite, $(\xi_{1}\xi_{2})^{r}\in E(T)$ for some $r\in \mathbb{N}$. It follows from Remark \ref{r1} that $Y_{1}\cap Y_{2}= \fix(\xi_{1}\xi_{2}) =\fix((\xi_{1}\xi_{2})^{r}) \in F(T)$, as required. \qed 

Notice that many examples can easily be found such that $F(T)$ is a subsemigroup of $\mathcal{SL}_{n}(1)$ even though $T$ itself is not a subsemigroup of $\mathcal{OPD}_{n}$.

\begin{corollary}\label{c7} 
	If $\mathcal{L}$ is a subsemigroup of $\mathcal{SL}_{n}(1)$, then $T=\bigcup\limits_{Y\in \mathcal{L}} \mathcal{OPD}_{n}(Y)$ is an isolated subsemigroup of $\mathcal{OPD}_{n}$.
\end{corollary} 

\proof Let $\alpha$ and $\beta$ be any two elements of $T$ such that $\fix(\alpha) =Y_{1}$ and $\fix(\beta) =Y_{2}$. If $Y_{3}=\fix(\alpha \beta)$, then by Remark \ref{r1}, we have $Y_{3}= Y_{1}\cap Y_{2}\in \mathcal{L}$. Thus, $\alpha \beta\in \mathcal{OPD}_{n}(Y_{3})$, which completes the proof. \qed 

\begin{lemma}\label{l8}
	Let $\alpha$ and $\beta$ be any two elements in $\mathcal{OPD}_{n}$ and let $\opd(\alpha)=p$,\, $\opd(\beta)=q$, and $\max(\fix(\alpha \beta))=m$. If $1<m<n$, then $m\leq \opd(\alpha \beta) \leq p$. In particular, 
	$$\opd(\alpha \beta) =\left\{ \begin{array}{cl}
		p &\mbox{if }\, p\alpha \leq q,\\
		r &\mbox{if }\, p\alpha >q,
		\end{array}\right.$$ 
	where $r=\max((\im(\alpha) \cap X_{q})\alpha^{-1})$.
\end{lemma}

\proof Since $\alpha$ and $\beta$ are order-preserving on $X_{p}$ and $X_{q}$, respectively, and since $m\in \fix(\alpha) \cap \fix(\beta)$, it follows that  $p\alpha \geq m\alpha =m$ and $q\beta \geq m\beta =m$. If $p\alpha \leq q$, then by the order-preserving property, we have $p\alpha \beta \geq m\beta=m$. Moreover, since $x\alpha \beta= 1\beta=1$ for all $x\in [p+1,n]$, it follows that $\opd(\alpha \beta) =p$.

\smallskip

Suppose that $p\alpha >q$, i.e. $p\alpha \in[q+1, n]$. Since $x\beta=1$ for all $x\in [q+1,n]$, we clearly have $x\alpha \beta=1$ for all $x\in [p,n]$, and so $\opd(\alpha \beta) <p$. Let $s=\max( \im(\alpha) \cap X_{q})$ and $r=\max(s\alpha^{-1})$, i.e. $r=\max((\im(\alpha) \cap X_{q})\alpha^{-1})$. Then it is clear that $m\leq s$. By the order-preserving property of $\beta_{\mid_{X_{q}}}$, we have $s\beta\geq m\beta =m>1$, and thus, $r\alpha \beta\geq m>1$. Moreover, since $(r+1)\alpha \notin X_{q}$ by the choice of $r$, we obtain $(r+1)\alpha \beta =1$, and so $\opd(\alpha \beta) =r$. \qed

A nonempty subset $U$ of $E(\mathcal{OPD}_{n})$ is called a \emph{closed subset} if $U$ satisfies the following two conditions:
\begin{itemize}
	\item [$(i)$] If $\fix(\xi_{1}) \cap \fix(\xi_{2}) =\{1\}$ for some $\xi_{1}, \xi_{2} \in U$, then $0_{n}\in U$; and 
	\item [$(ii)$] for all $\xi _{1}, \xi _{2}\in U$ with $\fix(\xi _{1}) \cap \fix(\xi
	_{2})\neq \{1\}$ and all $\alpha \in \mathcal{OPD}_{n}(\xi _{1})$, there exists $\xi_{3}\in U$ such that $\fix(\xi_{3})= \fix(\xi_{1}) \cap \fix(\xi_{2})$ and $\opd(\xi_{3})= \max((\im(\alpha) \cap X_{q})\alpha ^{-1})$, where $q=\opd(\xi_{2})$.
\end{itemize}
We denote the set of all closed subsets of $E(\mathcal{OPD}_{n})$ by $\mathcal{CL}$. Now we are able to classify the isolated subsemigroups of $\mathcal{OPD}_{n}$.

\begin{theorem}\label{t9}
	Let $T$ be a non-empty subset of $\mathcal{OPD}_{n}$. Then $T$ is an isolated subsemigroup of $\mathcal{OPD}_{n}$ if and only if $E(T)\in \mathcal{CL}$ and $T=\bigcup\limits_{\xi\in E(T)} \mathcal{OPD}_{n}(\xi)$.
\end{theorem}

\proof Let $T$ be an isolated subsemigroup of $\mathcal{OPD}_{n}$. By Lemma \ref{l2}, we first have $T=\bigcup \limits_{\xi \in E(T)} \mathcal{OPD}_{n}(\xi)$. Suppose there exist $\xi _{1}, \xi_{2}\in E(T)$ with $\fix(\xi_{1}) \cap \fix(\xi_{2}) =\{1\}$. By Remark \ref{r1}, since $\fix(\xi_{1} \xi _{2}) =\{1\}$,\,  $\xi _{1} \xi _{2}\in \mathcal{OPD}_{n}(0_{n})$, and so $0_{n}\in E(T)$. Let $\xi _{1}, \xi _{2}\in E(T)$ with $\fix(\xi _{1}) \cap \fix(\xi_{2}) \neq \{1\}$, and let $\alpha$ be an arbitrary element in $\mathcal{OPD}_{n}(\xi_{1})$. Then we have $\alpha \xi _{2}\in T$, and so $\fix(\alpha \xi _{2})= \fix(\alpha) \cap \fix(\xi_{2})= \fix(\xi_{1}) \cap \fix(\xi_{2})$. We let $\opd(\xi_{2})=q$ and put $r=\max ((\im(\alpha) \cap X_{q})\alpha^{-1})$. Since $r\alpha \in \im(\alpha) \cap X_{q}$, we notice that $r\alpha \xi _{2}\neq 1$. On the other hand, if $r+1\leq n$ exists, then we have $(r+1)\alpha \notin X_{q}$ by the choice of $r$, and so $(r+1)\alpha \xi _{2}=1$. Thus, $\opd(\alpha \xi _{2})=r$. Consequently, there exists $\xi _{3} \in E(T)$ such that $\fix(\xi_{3})= \fix(\xi_{1}) \cap \fix(\xi _{2})$ and $\opd(\xi_{3})=r$, i.e. $E(T)\in \mathcal{CL}$.

\smallskip

Suppose now that $E(T)\in \mathcal{CL}$ and $T=\bigcup \limits_{ \xi\in E(T)} \mathcal{OPD}_{n}(\xi)$. First, notice that $E(T)$ is nonempty since $E(T)\in \mathcal{CL}$. It is enough to show that $T$ is a subsemigroup of $\mathcal{OPD}_{n}$. Let $\alpha ,\beta \in T$. Then there exist $\xi_{1}, \xi_{2}\in E(T)$ such that $\alpha \in \mathcal{OPD}_{n}(\xi_{1})$ and $\beta \in \mathcal{OPD}_{n}(\xi_{2})$. If $\xi_{1} =\xi_{2}$, then by Lemma \ref{l4}, we have $\alpha \beta \in \mathcal{OPD}_{n} (\xi_{1}) \subseteq T$. Suppose that $\xi_{1} \neq \xi_{2}$. If $\fix(\xi_{1}) \cap \fix(\xi_{2}) =\{1\}$, then by Remark \ref{r1} and Lemma \ref{l2}, we have $\fix(\alpha \beta) =\{1\}$, and so  $\alpha \beta\in \mathcal{OPD}_{n}(0_{n}) \subseteq T$. If $\fix(\alpha \beta) =X_{n}$, then  $\alpha =\beta= 1_{n}\in T$.

\smallskip

Suppose that  $\fix(\xi_{1}) \cap \fix(\xi_{2}) \neq\{1\}, X_{n}$. Let $\opd(\xi _{2}) =q$. Since $E(T)\in \mathcal{CL}$, there exists $\xi _{3}\in E(T)$ such that $\fix(\xi _{3}) =\fix(\xi _{1}) \cap \fix(\xi _{2})$ and $\opd(\xi_{3}) =\max((\im(\alpha) \cap X_{q}) \alpha^{-1})$. By Lemma \ref{l8}, we also have $\opd(\alpha \beta)= \max((\im(\alpha) \cap X_{q}) \alpha ^{-1}) =\opd(\xi _{3})$. Thus, it follows from Lemma \ref{l4} that $\alpha \beta\in \mathcal{OPD}_{n} (\xi_{3})$. Therefore, $T$ is a subsemigroup of $\mathcal{OPD}_{n}$. \qed

It is easy to see that for any idempotent $\xi$ in $\mathcal{OPD}_{n} \setminus \{1_{n}\}$,\, $\mathcal{OPD}_{n}(\xi)$ is not necessary completely isolated. Moreover, by the relevant definitions, a proper subsemigroup $T$ of a semigroup $S$ is completely isolated if and only if its complement $\overline{T} =S \setminus T$ is a subsemigroup of $S$. Thus, if $T$ is completely isolated, then $\overline{T}$ is completely isolated as well. In particular,  $\mathcal{OPD}_{n} \setminus \{ 1_{n}\}$ and $\{1_{n}\}$ are both completely isolated subsemigroups of $\mathcal{OPD}_{n}$. Let $T$ be a proper subsemigroup of a semigroup $S$. Then it is clear that $E(\overline{T}) =E(S) \setminus E(T)$. 

\begin{theorem}\label{t10}
	Let $T$ be an isolated subsemigroup of $\mathcal{OPD}_{n}$. Then $T$ is a completely isolated subsemigroup of $\mathcal{OPD}_{n}$ if and only if $E(\overline{T})\in \mathcal{CL}$.
\end{theorem}

\proof Suppose that $T$ is a completely isolated subsemigroup of $\mathcal{OPD}_{n}$. Then $\overline{T}$ is completely isolated, and so an isolated subsemigroup of $\mathcal{OPD}_{n}$. By Theorem \ref{t9}, we obtain that $E(\overline{T})\in \mathcal{CL}$.

\smallskip

Suppose that $E(\overline{T}) \in \mathcal{CL}$. For every distinct two idempotents $\xi_{1}$ and $\xi_{2}$ of $E(\mathcal{OPD}_{n})$, since $\mathcal{OPD}_{n}(\xi_{1}) \cap \mathcal{OPD}_{n}(\xi_{2}) =\emptyset$, we notice that $\mathcal{OPD}_{n}$ is the disjoint union of the $\mathcal{OPD}_{n}(\xi)$'s. Moreover, since $E(S)$ is the disjoint union of $E(T)$ and $E(\overline{T})$, and since $T$ is isolated, it follows from Lemma \ref{l2} that $\overline{T}= \bigcup \limits_{\xi\in E(\overline{T})} \mathcal{OPD}_{n}(\xi)$. Therefore, by Theorem \ref{t9}, $\overline{T}$ is an (isolated) subsemigroup of $\mathcal{OPD}_{n}$, and so $T$ is a completely isolated subsemigroup of $\mathcal{OPD}_{n}$. \qed

Finally, we classify all convex subsemigroups of $\mathcal {OPD}_{n}$. We know that each convex subsemigroup of $\mathcal {OPD}_{n}$ contains $1_{n}$ and is (completely) isolated. Hence, the following theorem, together with Theorem \ref{t9}, classifies the convex subsemigroups of $\mathcal {OPD}_{n}$.

\begin{theorem}\label{t11}
	Let $T$ be an isolated subsemigroup of $\mathcal{OPD}_{n}$ with identity. Then $T$ is a convex subsemigroup of $\mathcal{OPD}_{n}$ if and only if $T=\mathcal {OPD}_{n}[Y]$, where $Y=\bigcap\limits_{\xi\in E(T)} \fix(\xi)$.
\end{theorem}

\proof Since $\mathcal {OPD}_{n}[Y]$ is a convex subsemigroup of $\mathcal{OPD}_{n}$, it is enough to prove the necessary part.

\smallskip

Suppose that $T$ is convex. Let $Y=\bigcap \limits_{\xi \in E(T)} \fix(\xi)$ and let $m=\max(Y)$. If we also let $\alpha_{Y}= \prod \limits_{\xi \in E(T)} \xi$, then there exists  $\xi_{Y} \in E(T)$ such that $\alpha_{Y} \in \mathcal{OPD}_{n}(\xi_{Y})$ since $T$ is isolated and $\alpha_{Y}\in T$. Finally, let $\xi_{Y,m}$ be the idempotent in $\mathcal{OPD}_{n}$ such that $\fix(\xi_{Y,m}) =Y$ and $\opd(\xi_{Y,m}) =m$. Since $\xi_{Y}\xi_{Y,m} =\xi_{Y} \in E(T)$, it follows from the convexity of $T$ that  $\xi_{Y,m} \in E(T)$. Moreover, for all $\beta \in  \mathcal{OPD}_{n}[Y]$, since $\xi_{Y,m} \beta= \xi_{Y,m}$ and by the convexity of $T$, we have $\beta \in T$. Thus, $\mathcal {OPD}_{n}[Y] \subseteq T$. Since $Y$ is the minimum element of $F(T)$, we conclude that $T= \mathcal {OPD}_{n}[Y]$.   \qed

\section{Generating sets of $\mathcal {OPD}_{n}(Y)$ and $\mathcal {OPD}_{n}[Y]$}

Recall that $\mathcal{OPD}_{n}(\{1\}) =N(\mathcal{OPD}_{n})$. Furthermore, it is shown in \cite[Theorem 8]{D2} that 
\begin{equation}\label{e2}
	\rank(N(\mathcal{OPD}_{n})) =-1+C_{n-1},
\end{equation}
where $C_{n}= \frac{1}{n+1} \binom{2n}{n}$ ($n$-th Catalan number) for $n\geq 1$. If $\{1,n\} \subseteq Y\subseteq X_{n}$, then $\lvert E(\mathcal {OPD}_{n}(Y)) \rvert=1$, i.e. $E_{Y}= \{\xi\}$ is a singleton, and so $\mathcal {OPD}_{n}(Y)= \mathcal {OPD}_{n}(\xi) =\mathcal {C}_{n}(\xi)$, whose minimum generating set was determined in \cite[Theorem 10]{D2} (see also, \cite[Theorem 5]{YK}). 

\begin{lemma}\label{l12}
	Let $Y=\{ 1=a_{1}< a_{2}< \cdots< a_{r}\}$ be a subset of $X_{n}$ such that $r\geq 2$ and $a_{r}\leq n-1$, and let $p=n-a_{r}+1$. If $a_{i+1}- a_{i}\leq 2$ for each $1\leq i\leq r-1$, then $\mathcal {OPD}_{n}(Y)$ is isomorphic to $N(\mathcal{OPD}_{p})$, and so $\rank(\mathcal{OPD}_{n}(Y)) =-1+C_{p-1}$.  
\end{lemma}

\proof Suppose that $a_{i+1}- a_{i}\leq 2$ for each $1\leq i\leq r-1$. Let $\alpha\in \mathcal {OPD}_{n}(Y)$ be arbitrary. Then note that for each $1\leq i\leq r-1$, we get $(a_{i}+1) \alpha =a_{i}$ when $a_{i+1}- a_{i}=2$, and we get $(a_{i}+1) \alpha =a_{i+1}$ when $a_{i+1}- a_{i}=1$. Thus, for every $\alpha, \beta\in \mathcal {OPD}_{n}(Y)$ and every $x\in [1, a_{r}]$, we obtain $x\alpha =x\beta$. Let $p=n-a_{r}+1$ and let $\alpha\in \mathcal {OPD}_{n}(Y)$. If we define $\hat{\alpha} :X_{p} \rightarrow X_{p}$ by  
$$x\hat{\alpha} =\left\{ \begin{array}{cl}
	(x+a_{r}-1)\alpha -a_{r}+1  &\mbox{if } x+a_{r}-1\leq \opd(\alpha) \\
				1				&\mbox{if } \opd(\alpha) <x+a_{r}-1, 
\end{array}\right.$$
then it is clear that $\hat{\alpha} \in N(\mathcal{OPD}_{p})$. It is also clear that the mapping $\psi :\mathcal {OPD}_{n}(Y) \rightarrow N(\mathcal{OPD}_{p})$, defined by $\alpha\psi =\hat{\alpha}$ for all $\mathcal{OPD}_{n}(Y)$, is an isomorphism. Thus, by (\ref{e2}), $\rank(\mathcal{OPD}_{n}(Y)) =\rank(N(\mathcal{OPD}_{p})) =-1+C_{p-1}$. \qed

Let $Y=\{ 1=a_{1}< a_{2}< \cdots< a_{r}\}$ with $r\geq 2$ and $a_{r}\leq n-1$, and let $\xi \in E_{Y}$. If there exists at least one $1\leq i\leq r-1$ such that $a_{i+1} -a_{i}\geq 3$, then it is shown in \cite[Theorem 10]{D2} that
\begin{equation}\label{e3}
\rank(\mathcal{OPD}_{n}(\xi))=\left(\prod_{i=1}^{r} C_{m_{i}-1}\right) 
- \left(\prod_{i=1}^{r} C_{m_{i}-2} \right),
\end{equation}
where $m_{i}=a_{i+1}-a_i$ for $1\leq i\leq r-1$ and $m_{r}=\opd(\xi)-a_{r}+1$ (with the assumption that $C_{k}=1$ if $k\leq0$).
   
\smallskip

Recall that any generating set $A$ for a semigroup $S$ must contain $S\setminus S^{2}$, which is crucial for the following result.

\begin{theorem}\label{t13}
	Let $Y=\{ 1=a_{1}< a_{2}< \cdots< a_{r}\}$ with $r\geq 2$ and $a_{r}\leq n-1$. If there exists $1\leq i\leq r-1$ such that $a_{i+1}- a_{i}\geq 3$, then
	$$\rank(\mathcal{OPD}_{n}(Y))=\sum\limits_{\xi\in E_{Y}}\left(\prod_{i=1}^{r} C_{m_{i}-1}\right) - \left(\prod_{i=1}^{r} C_{m_{i}-2} \right),$$
	where $m_{i}=a_{i+1}-a_i$ for $1\leq i\leq r-1$ and $m_{r}=\opd(\xi)-a_{r}+1$.  
\end{theorem}

\proof Suppose that there exists $1\leq i\leq r-1$ such that $a_{i+1}- a_{i}\geq 3$. Then, for every $\xi\in E_{Y}$, it is shown in \cite[Theorem 10]{D2} that  $\mathcal{OPD}_{n}(\xi) \setminus \mathcal{OPD}_{n}(\xi)^{2}$ is the minimum generating set of $\mathcal{OPD}_{n}(\xi)$. Thus, by Theorem \ref{t5} $(iii)$, we immediately conclude that $\bigcup\limits_{\xi\in E_{Y}} \left(\mathcal{OPD}_{n}(\xi) \setminus \mathcal{OPD}_{n}(\xi)^{2} \right)$ is a generating set of  $\mathcal{OPD}_{n}(Y)$. 

\smallskip

For every $a_{r}\leq m\leq n$, let 
$$P_{m}(Y)=X_{m} \setminus (Y\cup \{ a_{i}+1 : 1\leq i\leq r\}).$$
Then clearly $P_{m}(Y)$ is a nonempty subset of $[3,m]$, and we have the increasing sequence
$$P_{a_{r}}(Y)= P_{a_{r}+1}(Y) \subsetneqq P_{a_{r}+2}(Y) \subsetneqq \cdots \subsetneqq P_{n}(Y).$$
In addition, for any $\xi\in E_{Y}$, it is shown in \cite[Theorem 10]{D2} that 
$$\mathcal{OPD}_{n}(\xi) \setminus \mathcal{OPD}_{n}(\xi)^{2} =\{ \alpha\in \mathcal{OPD}_{n}(\xi) : x\alpha =x-1 \mbox{ for some }x\in P_{\opd(\xi)}(Y)\}. $$
Similarly, for any $\alpha, \beta\in \mathcal {OPD}_{n}(Y)$ and any $x\in P_{n}(Y)$, since $x(\alpha\beta) \leq x-2$, we have 
$$\mathcal{OPD}_{n}(Y) \setminus \mathcal{OPD}_{n}(Y)^{2}=\{ \alpha\in \mathcal{OPD}_{n}(Y) : x\alpha =x-1 \mbox{ for some }x\in P_{n}(Y)\},$$
and so $\mathcal{OPD}_{n}(\xi) \setminus \mathcal{OPD}_{n}(\xi)^{2} \subseteq \mathcal{OPD}_{n}(Y) \setminus \mathcal{OPD}_{n}(Y)^{2}$ for every $\xi\in E_{Y}$. Since, for every $a_{r}\leq m\leq n$, there exists a unique $\xi\in E_{Y}$ with $\opd(\xi)=m$, we have 
$$\mathcal{OPD}_{n}(Y) \setminus \mathcal{OPD}_{n}(Y)^{2}= \bigcup\limits_{\xi\in E_{Y}} \left(\mathcal{OPD}_{n}(\xi) \setminus \mathcal{OPD}_{n}(\xi)^{2}\right),$$
and so $\mathcal{OPD}_{n}(Y) \setminus \mathcal{OPD}_{n}(Y)^{2}$ is the minimum generating set of the $\mathcal{OPD}_{n}(Y)$. Since the $\mathcal{OPD}_{n}(\xi)$'s are pairwise disjoint, we obtain the desired rank via $(\ref{e3})$, as claimed. \qed

For each $2\leq k\leq n$, let
\begin{eqnarray*}
	&&\delta_{k}=\left(
	\begin{matrix}
		1 & 2 &\cdots & k & k+1 &\cdots & n\\
		1 & 2 &\cdots & k &  1  &\cdots & 1 \\
	\end{matrix}\right) \quad \mbox{and}\\
	&&\zeta_{k}=\left(
	\begin{matrix}
		1 & \cdots & k-1 &  k  & k+1 &\cdots & n\\
		1 & \cdots & k-1 & k-1 & k+1 &\cdots & n \\
	\end{matrix}\right),
\end{eqnarray*}
which are idempotent elements of $\mathcal{OPD}_{n}$. Note that $\delta_{n}=1_{n}$. Moreover, let 
$$F_{n}=\{ \delta_{k} : 2\leq k\leq n  \}\, \mbox{ and }\, G_{n}=\{ \zeta_{k} : 2\leq k\leq n  \}.$$
\begin{proposition}\label{p14}
	Each element in $F_{n}\cup G_{n}$ is undecomposable in $\mathcal{OPD}_{n}$.
\end{proposition}

\proof It is shown in \cite[Proposition 11]{D2} that every element of $G_{n}\cup \{ \delta_{n} \}$ is undecomposable in $\mathcal{OPD}_{n}$. It remains to show that every element of $F_{n} \setminus \{ \delta_{n} \}$ is undecomposable in $\mathcal{OPD}_{n}$. 

\smallskip

Let $2\leq k\leq n-1$. Assume that $\delta_{k}=\alpha \beta$ for some $\alpha, \beta\in \mathcal{OPD}_{n}$. By Remark \ref{r1}, notice that $[1,k] \subseteq \fix(\alpha),\, \fix(\beta)$. Then $(k+1)\alpha \neq k$, and so either  $(k+1)\alpha=1$ or $(k+1)\alpha=k+1$. In the first case, we have $\delta_{k}=\alpha$, and in the second case, we have  $\delta_{k}=\beta$. Thus, $\delta_{k}$ is undecomposable in $\mathcal{OPD}_{n}$. \qed

It is shown in \cite[Lemma 2.1]{PH1} that $G_{n} \cup\{ \delta_{n} \}$ is the minimum generating set of $\mathcal{C}_{n}$, and so $\rank(\mathcal{C}_{n})=n$. For every proper subset $Y\neq \{1\}$ of $X_{n}$ containing $1$, it is shown in \cite[Theorem 3.7]{AK} that $\{ \zeta_{k} : k\in X_{n} \setminus Y\}$ is the minimum generating set of $\mathcal{C}_{n}[Y] =\{ \alpha\in \mathcal{C}_{n} : Y\subseteq \fix(\alpha) \}$. Moreover, it is shown in \cite[Theorem 12]{D2} (see also \cite[Theorem 3.6]{LZL}) that $F_{n}\cup G_{n}$ is the minimum generating set of $\mathcal{OPD}_{n}$, and so $\rank(\mathcal{OPD}_{n}) =2n-2$. We observe that
$$ 
\mathcal{OPD}_{n}[Y] \cap \left(F_{n}\cup G_{n}\right) =\{ \delta_{k} : \max(Y)\leq k\leq n\} \cup \{ \zeta_{k} : k\in X_{n} \setminus Y\}.
$$
Let $FG_{n}[Y]= \mathcal{OPD}_{n}[Y] \cap \left(F_{n}\cup G_{n}\right)$. Then, by using these facts, we prove the following result.

\begin{theorem}\label{t15}
	Let $Y$ be a proper subset of $X_{n}$ with size $r\geq 2$ that contains $1$ and let $\max(Y)=q$. Then $FG_{n}[Y]$ is the minimum generating of $\mathcal{OPD}_{n}[Y]$, and so $\rank(\mathcal{OPD}_{n}[Y]) =2n-q-r+1$.
\end{theorem}

\proof Let $\alpha \in \mathcal{OPD}_{n}[Y]$ and put $m=\opd(\alpha)$. Thus $q\leq m\leq n$. If $m=n$, then $\alpha \in \mathcal{C}_{n}[Y]$, and so we immediately have $\alpha \in \langle FG_{n}[Y] \rangle$. Suppose that $q\leq m\leq n-1$. Clearly, there is an element $\beta$ in $\mathcal{C}_{n}[Y]$ such that the restriction of $\beta$ to $X_{m}$ is equal to the restriction of $\alpha$ to $X_{m}$, i.e. $\beta_{\mid_{X_{m}}}= \alpha_{\mid_{X_{m}}}$. Then it is clear that $\alpha =\delta_{m} \beta$,\, $\delta_{m} \in FG_{n}[Y]$ and that $Y\subseteq \fix(\alpha) \subseteq \fix(\beta)$. Since $\beta \in \mathcal{C}_{n}[Y]$, there exist $\theta_{1}, \ldots, \theta_{t} \in G_{n}$ such that $\beta =\theta_{1} \cdots \theta_{t}$. It follows from Remark \ref{r1} that $Y\subseteq \fix(\theta_{i})$ for every $1\leq i\leq t$, and so $\theta_{1}, \ldots, \theta_{t} \in FG_{n}[Y]$. Thus, we conclude that $\alpha \in \langle FG_{n}[Y]\rangle$, i.e. $FG_{n}[Y]$ is a generating set of $\mathcal{OPD}_{n}[Y]$. 

\smallskip

Since every element of $FG_{n}[Y]$ is undecomposable in $\mathcal{OPD}_{n}$ by Proposition \ref{p14}, and so in $\mathcal{OPD}_{n}[Y]$, $FG_{n}[Y]$ is the minimum a generating set of $\mathcal{OPD}_{n}[Y]$, and so $\rank(\mathcal{OPD}_{n}[Y]) =2n-q-r+1$. \qed

\end{document}